\documentclass[11pt,letterpaper]{article}
\usepackage[T1]{fontenc}
\usepackage{lmodern,amsmath,amssymb,amsthm,mathtools,microtype,booktabs}
\usepackage[margin=1.02in]{geometry}
\usepackage{xcolor}
\definecolor{ink}{HTML}{174B64}
\usepackage[colorlinks=true,allcolors=ink,bookmarksnumbered=true]{hyperref}
\hypersetup{pdftitle={Positive sectional curvature on the product of a six-sphere and a seven-sphere},
  pdfauthor={Kefeng Liu and Hao Xu}}
\numberwithin{equation}{section}
\newtheorem{theorem}{Theorem}[section]
\newtheorem{lemma}[theorem]{Lemma}

\newtheorem{conjecture}[theorem]{Conjecture}
\allowdisplaybreaks[1]
\title{Positive sectional curvature on \(S^6\times S^7\)}
\author{%
  \begin{tabular}{@{}c@{\qquad}c@{}}
    Kefeng Liu & Hao Xu\\
    \small\href{mailto:kefengliu@cqut.edu.cn}{\nolinkurl{kefengliu@cqut.edu.cn}} &
    \small\href{mailto:haoxu@cqut.edu.cn}{\nolinkurl{haoxu@cqut.edu.cn}}\\[0.4em]
    \multicolumn{2}{c}{\normalsize Chongqing University of Technology}
  \end{tabular}}
\date{}
\begin{document}
\maketitle
\begin{abstract}
We construct a real-analytic metric of strictly positive sectional
curvature on the standard product \(S^6\times S^7\).
The spheres \(S^6\) and \(S^7\) consist of the unit imaginary
octonions and all unit octonions, respectively. Their quaternionic
counterparts are \(S^2\) and \(S^3\). This pattern strongly suggests the
following conjecture. For integers \(1\le a\le b\), the standard
product \(S^a\times S^b\) admits a Riemannian metric of strictly
positive sectional curvature if and only if
\[
 (a,b)\in\{(2,2),(2,3),(3,3),(6,6),(6,7),(7,7)\}.
\]
Our construction supplies the last of these six examples.
If the conjecture holds, the list is exhaustive.
\end{abstract}

\section{The result and the construction}

\begin{theorem}\label{thm}
The standard smooth product \(S^6\times S^7\) admits a real-analytic
Riemannian metric of strictly positive sectional curvature. More
precisely, for the family \eqref{finalmetric} below one can fix
\(\lambda,\epsilon>0\) and find \(c,s_0>0\) such that
\[
 \min\sec\bigl(g_\epsilon+s(h+\lambda k)\bigr)\ge c s^2
 \qquad (0<|s|<s_0).
\]
\end{theorem}

Identify \(\mathbb R^8\) with the octonions and put \(e=1\).
We work on
\[
 M=V_2(\mathbb R^8)
 =\{(p,q): |p|=|q|=1,\ \langle p,q\rangle=0\}.
\]
The diffeomorphism \(M\to S^7\times S^6\) sends \((p,q)\) to
\((p,q\bar p)\), with inverse \((p,z)\mapsto(p,zp)\).
Indeed, \(\operatorname{Re}(q\bar p)=\langle q,p\rangle=0\)
and alternativity gives \((q\bar p)p=q\).
The circle acts by \(p+iq\mapsto e^{i\theta}(p+iq)\), with infinitesimal
generator \(T=(-q,p)\). Here \(i\) is the scalar imaginary unit in the
complexification. Write \(B=\operatorname{Gr}^+_2(\mathbb R^8)\) and
\(\pi:M\to B\) for the quotient.

\subsection{Related work on products of spheres}\label{related-products}

DeVito, Dom\'inguez-V\'azquez, Gonz\'alez-\'Alvaro and
Rodr\'iguez-V\'azquez \cite[Theorem~B]{DDGR} constructed a metric of positive
second intermediate Ricci curvature on \(S^6\times S^7\). This
condition requires \(\sec(X,Y)+\sec(X,Z)>0\) for every orthonormal
triple \(X,Y,Z\). It allows individual two-planes of zero curvature.

On \(S^2\times S^2\), Brendle and Hung \cite[Theorem~1.1]{BH} obtain positive
sectional curvature by a third-order perturbation of a Cheeger-deformed
metric. Cavenaghi, Georgiev and Speran\c{c}a \cite[Theorem~1.2]{CGS} construct
positively curved metrics for which projection onto one factor is
a Riemannian submersion. Fang and Wu \cite[Theorem~1]{FW} give an explicit
metric and prove positivity by a second-variation argument.

Guo, Fang and Lu \cite[Theorem~1.1]{GFL} realize \(S^2\times S^3\) as
the circle bundle of Chern class \((1,1)\) over \(S^2\times S^2\).
Their perturbation varies along the
fibers and produces a positive second-order term in the Gauss
equation. Ottenburger \cite[Theorem~1.1]{Ottenburger} constructs positively
curved metrics on circle bundles over the same base whenever both
Chern coefficients are nonzero. If the coefficients are also
coprime, the total space is diffeomorphic to \(S^2\times S^3\).
Guo, Fang and Lu \cite[Theorem~1.1]{GFL33} also construct a positively curved
metric on \(S^3\times S^3\).

Li and Petersen \cite[Theorems~1.1 and~1.2]{LP} construct positively curved metrics on
\(S^7\times S^7\) using the octonions. We
\cite[Theorem~1.1]{LX} adapt the method of Li-Petersen to \(S^6\times S^6\)
using the imaginary octonions. In both constructions every plane
of minimum sectional curvature is tangent to a fixed, totally
geodesic \(S^3\times S^3\). A quaternionic product also enters
our proof for \(S^6\times S^7\). We use it to estimate the
second variation along one family of flat tori.

There are also recent works \cite{HLY,LLY}
about positive sectional curvature on exotic spheres, solving a long-standing question posed by S.-T. Yau.

\subsection{Two conjectures on products of spheres}\label{product-conjectures}

For which positive integers \(a\le b\) does the standard smooth
product \(S^a\times S^b\) admit a metric of strictly positive sectional
curvature? We order the dimensions because interchanging the factors
is a diffeomorphism. Theorem~\ref{thm} completes a pattern among the
examples in Section~\ref{related-products}. The three products of
\(S^2\) and \(S^3\), allowing repetition, have counterparts obtained
by replacing \(S^2\) by \(S^6\) and \(S^3\) by \(S^7\). In particular,
\(S^6\times S^7\) plays the same role in the second triple as
\(S^2\times S^3\) in the first. One possible answer is that these
two triples exhaust the list.

\begin{conjecture}[Restricted conjecture]\label{restricted}
Let \(1\le a\le b\) be integers. The standard product \(S^a\times S^b\)
admits a Riemannian metric of strictly positive sectional curvature
if and only if
\[
 (a,b)\in\{(2,2),(2,3),(3,3),(6,6),(6,7),(7,7)\}.
\]
\end{conjecture}

The constructions cited above and Theorem~\ref{thm} address the
existence direction. The other direction would require an obstruction
applying to \emph{every} Riemannian metric on each product outside
the list. The following observations explain both the appeal of this
restriction and the difficulty of deducing it from the examples.

\paragraph{Why the quaternions give \(S^2\) and \(S^3\).}
For a Euclidean space \(V\), write \(S(V)=\{v\in V:|v|=1\}\)
for its unit sphere.
Every quaternion has a unique expression
\[
 q=q_0+q_1i+q_2j+q_3k,\qquad
 |q|^2=q_0^2+q_1^2+q_2^2+q_3^2,
\]
where the four coefficients are real. The real part is \(q_0\)
and the imaginary part is \(q_1i+q_2j+q_3k\). Thus
\[
 \mathbb H=\mathbb R1\oplus\operatorname{Im}\mathbb H,\qquad
 \dim_{\mathbb R}\mathbb H=4,\qquad
 \dim_{\mathbb R}\operatorname{Im}\mathbb H=3.
\]
The notation \(S(\mathbb H)\) denotes the sphere of all unit
quaternions, while \(S(\operatorname{Im}\mathbb H)\) denotes the
sphere of unit imaginary quaternions, those with real part zero.
Explicitly,
\[
 \begin{aligned}
 S(\mathbb H)
   &=\{q\in\mathbb H:q_0^2+q_1^2+q_2^2+q_3^2=1\}=S^3,\\
 S(\operatorname{Im}\mathbb H)
   &=\{q\in\mathbb H:q_0=0,\ q_1^2+q_2^2+q_3^2=1\}=S^2.
 \end{aligned}
\]
Thus the hyperplane \(q_0=0\) cuts out the equatorial two-sphere
\(S(\operatorname{Im}\mathbb H)\) in the three-sphere \(S(\mathbb H)\).
Taking two unit imaginary quaternions gives \(S^2\times S^2\).
Allowing the second quaternion to have a real part gives
\(S^2\times S^3\). Allowing both to have real parts gives
\(S^3\times S^3\). Interchanging the two factors adds no further
pair of dimensions.

\paragraph{Why the octonions give \(S^6\) and \(S^7\).}
Choose an orthonormal basis \(1,e_1,\ldots,e_7\) of the octonions
with \(e_1,\ldots,e_7\) imaginary. An octonion has eight real
coordinates,
\[
 p=p_0+p_1e_1+\cdots+p_7e_7,\qquad
 |p|^2=p_0^2+p_1^2+\cdots+p_7^2 .
\]
The real axis is spanned by \(1\), and its orthogonal complement
is the seven-dimensional space of imaginary octonions. In particular,
\[
 \mathbb O=\mathbb R1\oplus\operatorname{Im}\mathbb O,\qquad
 \dim_{\mathbb R}\mathbb O=8,\qquad
 \dim_{\mathbb R}\operatorname{Im}\mathbb O=7.
\]
The condition \(|p|=1\) cuts out \(S^7\) in \(\mathbb R^8\).
A unit imaginary octonion satisfies the two equations
\[
 p_0=0,\qquad p_1^2+\cdots+p_7^2=1 .
\]
The first places \(p\) in \(\mathbb R^7\), and the second cuts
out the unit six-sphere in that space. Thus
\[
 S(\operatorname{Im}\mathbb O)=S^6\subset S(\mathbb O)=S^7.
\]
The three choices for the two factors now give
\[
 \begin{aligned}
 S(\operatorname{Im}\mathbb O)\times S(\operatorname{Im}\mathbb O)
     &=S^6\times S^6,\\
 S(\operatorname{Im}\mathbb O)\times S(\mathbb O)
     &=S^6\times S^7,\\
 S(\mathbb O)\times S(\mathbb O)
     &=S^7\times S^7.
 \end{aligned}
\]
In the middle product, for example, a point is a pair \((z,p)\)
where \(z\) is a unit imaginary octonion and \(p\) is any unit
octonion. The two choices are independent. We will see below how
multiplication converts this pair into two \emph{orthogonal} unit
octonions, as required by the frame description of Theorem~\ref{thm}.

\paragraph{The six products.}
The two equatorial inclusions \(S^2\subset S^3\) and \(S^6\subset S^7\)
give the same three choices of factors. The table pairs the examples
according to those choices and gives a source for each metric.

\begin{center}
\begin{tabular}{@{}lcc@{}}
\toprule
Choice of unit vectors & Quaternions \(\mathbb H\) & Octonions \(\mathbb O\)\\
\midrule
Both imaginary & \(S^2\times S^2\) \cite{BH} & \(S^6\times S^6\) \cite{LX}\\[3pt]
First imaginary, second arbitrary
 & \(S^2\times S^3\) \cite{GFL} & \(S^6\times S^7\) (Theorem~\ref{thm})\\[3pt]
Both arbitrary & \(S^3\times S^3\) \cite{GFL33} & \(S^7\times S^7\) \cite{LP}\\
\bottomrule
\end{tabular}
\end{center}

Hurwitz's theorem \cite[Theorem~1]{Baez} classifies finite-dimensional
real unital normed division algebras as
\(\mathbb R,\mathbb C,\mathbb H,\mathbb O\). The unit spheres in
\(\mathbb R\) and \(\mathbb C\) are \(S^0\) and \(S^1\), so neither
algebra contributes a pair with \(a,b\ge2\). This accounts for the
two columns. Requiring both factors to come from the \emph{same}
algebra is an additional restriction in Conjecture~\ref{restricted}.
For example, \(S^3=S(\mathbb H)\) and \(S^7=S(\mathbb O)\) each
occur in the table, but \(S^3\times S^7\) does not.

\par\goodbreak
\begin{samepage}
\paragraph{Geometric significance of the four dimensions.}
Four facts connect the spheres in the two columns of the table.
\begin{itemize}
\setlength{\itemsep}{3pt}
\item \textbf{Parallelizability.} \(S^3\) and \(S^7\) are the only
parallelizable spheres of dimension greater than one \cite{BM}.
\item \textbf{Almost complex structures.} \(S^2\) and \(S^6\) are
the only positive-dimensional spheres admitting almost complex
structures.
\item \textbf{Vector cross products.} Nontrivial binary vector
cross products exist precisely in dimensions \(3\) and \(7\),
on \(\operatorname{Im}\mathbb H\) and \(\operatorname{Im}\mathbb O\),
respectively \cite{BG}.
\item \textbf{Unit tangent bundles.} Quaternionic and octonionic
multiplication give the respective diffeomorphisms
\[
 T^1S^3\cong S^2\times S^3,\qquad T^1S^7\cong S^6\times S^7.
\]
\end{itemize}
The last fact links the middle row of the table to our construction.
We first describe the two diffeomorphisms explicitly.
\end{samepage}

\paragraph{The quaternionic product \(S^2\times S^3\).}
Fix a unit quaternion \(p\in S^3\). Since \(|zp|=|z|\),
right multiplication by \(p\) is an orthogonal linear transformation
of \(\mathbb R^4\). It takes the orthonormal basis \(1,i,j,k\)
to \(p,ip,jp,kp\). The last three vectors therefore form an
orthonormal basis of \(p^\perp=T_pS^3\). In particular every unit
tangent vector at \(p\) is uniquely of the form
\[
 q=z_1ip+z_2jp+z_3kp=zp,\qquad
 z=z_1i+z_2j+z_3k,\qquad z_1^2+z_2^2+z_3^2=1 .
\]
The coefficients of the tangent vector give precisely the point
\(z\in S^2\). As \(p\) varies, the three fields \(ip,jp,kp\)
give a global orthonormal frame on \(S^3\). We obtain mutually
inverse smooth maps
\[
 \begin{aligned}
 S^2\times S^3&\longrightarrow T^1S^3,
     &(z,p)&\longmapsto(p,zp),\\
 T^1S^3&\longrightarrow S^2\times S^3,
     &(p,q)&\longmapsto(q\bar p,p).
 \end{aligned}
\]
Here \(\operatorname{Re}(q\bar p)=\langle q,p\rangle=0\) and
\(|q\bar p|=1\). Quaternionic associativity gives \((q\bar p)p=q\)
and \((zp)\bar p=z\).

\paragraph{The octonionic product \(S^6\times S^7\).}
Fix a unit octonion \(p\in S^7\). The norm identity again implies
that right multiplication by \(p\) is orthogonal, now on
\(\mathbb R^8\). It carries \(1,e_1,\ldots,e_7\) to
\(p,e_1p,\ldots,e_7p\). Hence the seven vectors
\[
 e_1p,\ e_2p,\ e_3p,\ e_4p,\ e_5p,\ e_6p,\ e_7p
\]
form an orthonormal basis of the seven-dimensional tangent space
\(T_pS^7\). A unit tangent vector in this basis has the form
\[
 q=z_1e_1p+\cdots+z_7e_7p=zp,\qquad
 z=z_1e_1+\cdots+z_7e_7,\qquad z_1^2+\cdots+z_7^2=1 .
\]
Thus \(S^7\) specifies the base point \(p\), while \(S^6\)
specifies a unit direction in \(T_pS^7\). The maps are
\[
 \begin{aligned}
 S^6\times S^7&\longrightarrow T^1S^7,
     &(z,p)&\longmapsto(p,zp),\\
 T^1S^7&\longrightarrow S^6\times S^7,
     &(p,q)&\longmapsto(q\bar p,p).
 \end{aligned}
\]
There is one algebraic point to check. Octonion multiplication is
nonassociative, but \(\bar p=2p_0-p\) and right alternativity
gives \((up)p=u(p^2)\) for every octonion \(u\). Consequently
\[
 (up)\bar p=2p_0(up)-(up)p=u(2p_0p-p^2)=u,
\]
since \(2p_0p-p^2=p\bar p=1\). Replacing \(p\) by \(\bar p\)
also gives \((u\bar p)p=u\). This verifies both inverse identities.
At \(p=1\) the unit tangent sphere is exactly
\(S(\operatorname{Im}\mathbb O)=S^6\). The seven fields above
identify that same sphere of coefficients with the unit tangent
sphere at every other \(p\).

These global frames trivialize the tangent bundles of \(S^3\)
and \(S^7\). This property is called parallelizability. By the
theorem of Bott and Milnor \cite{BM}, these are the only
parallelizable spheres of dimension greater than one.

\paragraph{The two circle bundles.}
A unit tangent vector \(q\) at \(p\) specifies an ordered orthonormal
frame \((p,q)\). Rotating this frame preserves the oriented plane
that it spans, and any two oriented orthonormal bases of that plane
differ by a unique rotation. The two products in the middle row
of the table therefore carry the principal circle bundles
\[
 \begin{aligned}
 S^1&\longrightarrow T^1S^3\cong S^2\times S^3
      \longrightarrow\operatorname{Gr}^+_2(\mathbb R^4),\\
 S^1&\longrightarrow T^1S^7\cong S^6\times S^7
      \longrightarrow\operatorname{Gr}^+_2(\mathbb R^8).
 \end{aligned}
\]
For instance, on \(S^6\times S^7\) write \(q=zp\). Frame rotation
through \(\theta\) sends the first vector to
\(p_\theta=\cos\theta\,p-\sin\theta\,zp\).
Since \(z(zp)=(z^2)p=-p\), its second vector is
\(\sin\theta\,p+\cos\theta\,zp=zp_\theta\).
In product coordinates the circle action therefore reads
\[
 (z,p)\longmapsto \bigl(z,(\cos\theta-z\sin\theta)p\bigr).
\]
The point \(z\in S^6\) stays fixed while \(p\) runs along the
great circle in \(S^7\) spanned by \(p\) and \(zp\). This is the
circle shortened in our construction.

There is an important difference between the bases of the two
bundles. In the quaternionic case
\(\operatorname{Gr}^+_2(\mathbb R^4)\cong S^2\times S^2\).
Indeed, a unit simple bivector \(\omega\) representing an oriented
plane has self-dual and anti-self-dual parts
\(\omega_\pm=(\omega\pm *\omega)/2\) of equal norm \(1/\sqrt2\),
since \(\omega\wedge\omega=0\). The pair
\((\sqrt2\,\omega_+,\sqrt2\,\omega_-)\) lies on the unit spheres
of the two three-dimensional Hodge summands. Conversely, for unit
bivectors \(u_+,u_-\) in these summands, \((u_++u_-)/\sqrt2\)
is unit and has zero wedge square, hence is simple in dimension
four. These maps are smooth inverses. This recovers the base of
the circle bundle in \cite{GFL}.

In the octonionic case the quotient
\(B=\operatorname{Gr}^+_2(\mathbb R^8)\) has dimension twelve,
just like \(S^6\times S^6\). The two spaces have different second
homotopy groups. In fact the homotopy exact sequence of the second
circle bundle contains
\[
 0=\pi_2(S^6\times S^7)\longrightarrow
 \pi_2(B)\longrightarrow\pi_1(S^1)
 \longrightarrow\pi_1(S^6\times S^7)=0 .
\]
It follows that \(\pi_2(B)\cong\mathbb Z\), whereas
\(\pi_2(S^6\times S^6)=0\). Thus the passage from \(S^2\times S^3\)
to \(S^6\times S^7\) preserves the frame rotation, but changes
the topology of the quotient. In particular the metric on
\(S^6\times S^6\) in \cite{LX} cannot serve directly as a metric
on the base of this circle bundle.

\paragraph{Cross products and almost complex spheres.}
The numbers two and six have a second geometric interpretation.
For \(x,y\) both in \(\operatorname{Im}\mathbb H\) or both in
\(\operatorname{Im}\mathbb O\), multiplication decomposes as
\[
 xy=-\langle x,y\rangle+x\times y,\qquad
 x\times y=\tfrac12(xy-yx).
\]
Indeed \(\overline{xy}=yx\) for imaginary \(x,y\), and polarizing
\(x^2=-|x|^2\) gives \(xy+yx=-2\langle x,y\rangle\).
The identities
\(\langle xy,x\rangle=|x|^2\langle y,1\rangle\) and
\(\langle xy,y\rangle=|y|^2\langle x,1\rangle\)
show that \(x\times y\) is perpendicular to both arguments.
Taking squared norms gives
\[
 |x\times y|^2=|x|^2|y|^2-\langle x,y\rangle^2 .
\]

On \(S^2\) a point \(x\) is a unit imaginary quaternion, and
\(T_xS^2\) is the two-dimensional subspace of imaginary quaternions
perpendicular to \(x\). For \(y\in T_xS^2\) put \(J_x y=x\times y=xy\).
At the point \(x=i\), for example, the tangent plane is spanned by
\(j,k\), and \(J_i j=k\), \(J_i k=-j\). Thus \(J_i\) is a rotation
through a right angle. At every \(x\in S^2\) we have
\(J_x^2y=x(xy)=-y\). In real dimension two every almost complex
structure is integrable. Here the rotation through a right angle
for the oriented round metric gives the usual complex structure
on \(S^2\).

On \(S^6\) a point \(x\) is a unit imaginary octonion, and
\[
 T_xS^6=\{y\in\operatorname{Im}\mathbb O:\langle x,y\rangle=0\}
\]
has real dimension six. Again set \(J_x y=x\times y=xy\).
The cross product is imaginary and perpendicular to \(x\), so
\(J_x\) maps this tangent space to itself. Left alternativity and
multiplicativity of the norm give
\[
 J_x^2y=x(xy)=(x^2)y=-y,\qquad |J_x y|=|y|.
\]
In the multiplication convention of Section~2, at \(x=e_1\)
the three pairs of tangent vectors are
\[
 J_{e_1}e_2=e_3,\qquad J_{e_1}e_4=e_5,\qquad J_{e_1}e_6=e_7 .
\]
Thus \(J_{e_1}\) rotates three mutually orthogonal two-planes,
and \(T_{e_1}S^6\) has complex dimension three. The formula for
\(J_x\) varies smoothly with \(x\), giving an orthogonal almost
complex structure on \(S^6\). By the theorem of Borel and Serre,
\(S^2\) and \(S^6\) are the only
positive-dimensional spheres admitting almost complex structures.

The link to the present curvature calculation is explicit.
The three-form \(\varphi\) on \(\mathbb R^7\) in Section~2 satisfies
\[
 \varphi(x,y,z)=\langle J_x y,z\rangle
 \qquad (x\in S^6,\ y,z\in T_xS^6).
\]
The same cross product determines the \(G_2\) projection in
\eqref{proj}. The construction uses no integrability assumption.

One can also recover the restriction to cross products in dimensions
three and seven directly from Hurwitz's theorem \cite{Baez,BG}.
Suppose a finite-dimensional Euclidean space \(V\) carries a
nonzero bilinear cross product satisfying the orthogonality and
norm identities above. Define multiplication on
\(\mathbb R\oplus V\) by
\[
 (s,x)(t,y)=(st-\langle x,y\rangle,\,sy+tx+x\times y).
\]
The cross terms involving \(x\times y\) vanish. The terms
\(-2st\langle x,y\rangle\) and \(2st\langle x,y\rangle\)
cancel, leaving the squared norm
\((s^2+|x|^2)(t^2+|y|^2)\). The product has identity \((1,0)\),
and left and right multiplication by a nonzero element are
injective, hence bijective. Since \(x\times x=0\), a nonzero
cross product requires \(\dim V\ge2\). Hurwitz's theorem then
gives \(\mathbb R\oplus V\cong\mathbb H\) or
\(\mathbb R\oplus V\cong\mathbb O\). In the first case \(V\) has
dimension three and \(S(V)=S^2\). In the second case \(V\) has
dimension seven and \(S(V)=S^6\).

\paragraph{How far does the dimension argument go?}
The classification theorems explain the special structures on the
individual factors. To deduce Conjecture~\ref{restricted} one would
still have to show why positive curvature on the product forces
both dimensions to come from a single column of the table. In
particular, a metric on \(S^a\times S^b\) need not make the two
factor distributions orthogonal or make the factor slices totally
geodesic. Even the existence of a parallelization on each odd
factor would leave \(S^3\times S^7\) to be decided. This raises
the possibility that the pattern reflects the tools available for
constructing the metrics. The following conjecture gives the
opposite extreme.

\begin{conjecture}[Unrestricted conjecture]\label{unrestricted}
For positive integers \(a,b\), the standard product \(S^a\times S^b\)
admits a metric of strictly positive sectional curvature if and only
if \(\min\{a,b\}\ge2\).
\end{conjecture}

The necessity is immediate from Bonnet--Myers. If a metric on the
compact product has \(\sec>0\), its minimum sectional curvature is
some \(\kappa>0\), so
\(\operatorname{Ric}\ge(a+b-1)\kappa g\). The fundamental group
must then be finite. On the other hand,
\[
 \pi_1(S^a\times S^b)=\pi_1(S^a)\times\pi_1(S^b)
\]
contains a copy of \(\mathbb Z\) whenever a factor is a circle.
For \(a,b\ge2\) the group is trivial. Thus the open direction asks
whether every simply connected product of two positive-dimensional
spheres admits strictly positive sectional curvature.

\paragraph{Topological evidence and parity.}
Suppose \(a,b\ge2\) and set \(P=S^a\times S^b\). The K\"unneth
formula gives the Poincar\'e polynomial
\[
 \sum_i b_i(P;\mathbb Q)t^i=(1+t^a)(1+t^b).
\]
In particular the sum of the Betti numbers is four, including when
\(a=b\), in which case the middle Betti number is two. Substitution
of \(t=-1\) gives
\[
 \chi(P)=(1+(-1)^a)(1+(-1)^b)
 =\begin{cases}
 4 & \text{if both dimensions are even},\\
 0 & \text{if at least one dimension is odd}.
 \end{cases}
\]
Each column in the table contains all three parity types. The
first row has Euler characteristic four. The middle row has odd
total dimension, so its Euler characteristic necessarily vanishes.
The last row is more significant for the positive-curvature case
of Hopf's sign conjecture. Both \(S^3\times S^3\) and
\(S^7\times S^7\) have even dimension and Euler characteristic zero,
yet the metrics in \cite{GFL33,LP} have strictly positive sectional
curvature. Thus parity alone cannot exclude any of the three types.

The rational homotopy groups are equally simple. For \(n\ge2\),
\(\pi_i(S^n)\otimes\mathbb Q\) is one-dimensional in degree \(n\)
and, when \(n\) is even, also in degree \(2n-1\). It vanishes in
all other positive degrees \cite{Serre}. Homotopy groups commute
with products, so the sum of the rational homotopy ranks of \(P\)
is two, three or four according as zero, one or two factors have
even dimension. In particular every such \(P\) is rationally
elliptic.

There is also a uniform calculation of the spin obstruction.
Writing \(\underline{\mathbb R}^{\,k}\) for a trivial real bundle,
the outward unit normal to \(S^n\) gives
\(TS^n\oplus\underline{\mathbb R}\cong\underline{\mathbb R}^{\,n+1}\).
Pulling back the two identities by the projections and taking
their direct sum gives
\[
 TP\oplus\underline{\mathbb R}^{\,2}
 \cong\underline{\mathbb R}^{\,a+b+2}.
\]
Thus \(P\) is stably parallelizable and spin. If \(g_a,g_b\)
denote the unit round metrics, their product \(g_0\) satisfies
\[
 \operatorname{Ric}_{g_0}=(a-1)g_a\oplus(b-1)g_b,\qquad
 \operatorname{scal}_{g_0}=a(a-1)+b(b-1)>0.
\]
The Lichnerowicz formula
\(D^2=\nabla^*\nabla+\operatorname{scal}_{g_0}/4\) therefore
excludes harmonic spinors and gives
\(\alpha(P)=0\in KO_{a+b}(\mathrm{pt})\) \cite{Hitchin}.
This argument applies equally to \(S^2\times S^4\) and
\(S^6\times S^7\), although only the latter occurs in the table.

\paragraph{The geometric difficulty.}
For a \(g_0\)-orthonormal pair \(X=(X_1,X_2)\), \(Y=(Y_1,Y_2)\),
the product curvature formula gives
\[
 K_{g_0}(X,Y)=|X_1\wedge Y_1|^2+|X_2\wedge Y_2|^2.
\]
Both terms vanish exactly when the plane projects to a line in
each factor. Indeed the two projected spaces then have dimension
at most one, and their direct sum must contain the original
two-plane. The plane is therefore spanned by \((u,0)\) and
\((0,v)\) for suitable unit vectors \(u,v\). At each point these
flat planes form a copy of
\(\mathbb R P^{a-1}\times\mathbb R P^{b-1}\).
Each lies on a totally geodesic flat torus obtained by taking the
product of two great circles. Changing the radii of the spheres
leaves every one of these planes flat.

This explains why the topological evidence for
Conjecture~\ref{unrestricted} is limited. Every pair passes the
same tests, but strict positivity requires control over the entire
family of mixed planes and the planes near them. In the present
paper the deformations of Section~2 reduce the problem to the two
families in Lemma~\ref{flat}. It remains unclear how to obtain a
comparable reduction for arbitrary \(a,b\).

\paragraph{Cases that distinguish the conjectures.}
The following five products separate different features of the
constructions in the table.
\begin{enumerate}
\item \emph{\(S^2\times S^4\).}
This is the first pair outside the table with \(a,b\ge2\), in
order of total dimension. The other such product in dimension six,
\(S^3\times S^3\), has Euler characteristic zero, whereas
\(S^2\times S^4\) has Euler characteristic four. Consider the circle
acting by rotations about an axis on \(S^2\) and trivially on
\(S^4\). If this action were isometric for a positively curved
metric, the two poles would give disjoint totally geodesic copies of \(S^4\)
as components of the fixed point set. Since \(4+4\ge6\), this
contradicts Frankel's intersection theorem \cite[Theorem~1]{Frankel}.
The argument excludes metrics with this particular symmetry.

\item \emph{\(S^3\times S^7\).}
Both factors are parallelizable. The inclusion
\(\mathbb H\subset\mathbb O\) makes it natural to try restricting
a positively curved metric on \(S^7\times S^7\) to the unit
quaternions in its first factor. If the resulting submanifold
were totally geodesic, positivity would follow from the Gauss
equation, as it does for the \(S^3\times S^3\) in \cite{LP}.
There is a precise obstruction to this approach. By Wilking's
connectedness lemma \cite[Theorem~2.1(a)]{Wilking}, the inclusion
of a closed totally geodesic embedded submanifold of codimension
\(k\) in a closed positively curved \(n\)-manifold is
\((n-2k+1)\)-connected. Here \(n=14\) and \(k=4\), so the inclusion
would be \(7\)-connected and would induce an isomorphism on
\(\pi_3\). This is impossible because
\[
 \pi_3(S^3\times S^7)=\mathbb Z,\qquad
 \pi_3(S^7\times S^7)=0.
\]
For \(S^3\times S^3\) the codimension is eight, so the same
argument imposes no such condition. An intrinsic construction on
\(S^3\times S^7\) could still exploit quaternionic multiplication
on the first factor and octonionic multiplication on the second.

\item \emph{\(S^4\times S^4\).}
Here the two factors have equal dimension, but neither admits an
almost complex structure. The identification
\(S^4=\mathbb H P^1\) suggests using the product of two Hopf maps
\[
 S^7\times S^7\longrightarrow
 \mathbb H P^1\times\mathbb H P^1 .
\]
This is the quotient by a free \(\operatorname{Sp}(1)^2\)-action.
One cannot simply descend a positively curved invariant metric
from the total space. Any circle in the acting group would give
a nowhere vanishing Killing field \(Z\) on an even-dimensional
compact positively curved manifold. To see the contradiction,
minimize \(|Z|^2\). At a minimum the skew map \(\nabla Z\) kills
\(Z\) and has even nullity, so it also kills a nonzero
\(v\perp Z\). Along the geodesic with initial velocity \(v\)
the Killing field is Jacobi, giving
\[
 \left.\frac{d^2}{dt^2}\right|_{0}\frac{|Z|^2}{2}
 =-\langle R(Z,v)v,Z\rangle<0.
\]
O'Neill's formula \cite{ON} leaves open a different approach.
For a Riemannian submersion \(\rho\) and an orthonormal horizontal
pair \(X,Y\), one has
\[
 K_{\rm base}(d\rho X,d\rho Y)
 =K_{\rm total}(X,Y)+3|\mathcal A_XY|^2 .
\]
Only this sum needs to be positive. For the round product both
terms vanish on mixed horizontal planes, since horizontal lifts
from different factors commute.

\item \emph{\(S^4\times S^5\).}
The dimensions differ by one, just as in the middle row.
For every \(n\) the unit tangent bundle \(T^1S^n\) has fiber
\(S^{n-1}\) and carries the frame rotation used above. At \(n=5\)
the tangent bundle is nontrivial, so the global orthonormal frame
used to identify the unit tangent bundle with a product is
unavailable. The case tests whether one can obtain the same
curvature gain directly on a product of adjacent dimensions.

\item \emph{\(S^2\times S^7\).}
This product combines the smallest and the largest dimensions
in the table. It has the same parity type as \(S^6\times S^7\),
but the difference in dimensions is five. Restricting the first
factor of our product to a two-sphere cannot give a totally
geodesic submanifold. Indeed \(n=13\) and \(k=4\) in Wilking's
lemma, so the inclusion would induce an isomorphism on \(\pi_2\),
whose values are \(\mathbb Z\) and zero, respectively.
This leaves the question of constructing a metric directly on
the product with the smaller first factor.
\end{enumerate}

A positive example in any of these cases would disprove
Conjecture~\ref{restricted}. A nonexistence theorem for any of
them would disprove Conjecture~\ref{unrestricted}. Both conjectures
could fail if some, but not all, simply connected products outside
the table admit positive sectional curvature.

\subsection{Main idea of the proof of Theorem~\ref{thm}}

Our construction is inspired by the short-circle deformation of
Guo, Fang and Lu \cite{GFL} on \(S^2\times S^3\), together with
the octonionic approach of Li and Petersen \cite{LP} on
\(S^7\times S^7\) and its adaptation by us \cite{LX} to
\(S^6\times S^6\). Brendle and Hung \cite[Sections~2 and~5]{BH}
study the variation of the minimum over planes at a given point.
As in Li and Petersen \cite[Section~1.2]{LP}, we minimize in the
directions transverse to the flat locus, allowing both the point
and the plane to vary. The main new difficulty is to
overcome a degeneracy of the circle-dependent perturbation along
an additional family of flat tori.

We start with the normal homogeneous metric on the space of
orthonormal two-frames. After successive Cheeger deformations by
\(\operatorname{Spin}(7)\) and \(G_2\), we shorten the circle that
rotates each frame in its plane. The resulting metric \(g_\epsilon\)
has nonnegative sectional curvature. Lemma~\ref{flat} shows that
every zero-curvature plane is tangent to a flat torus generated by
two great circles. In family~I one of the circles passes through
the octonion \(1\). In family~II both circles lie in the imaginary
octonions.

The key is to keep the induced metrics on these tori flat while
changing their second fundamental forms. By the Gauss equation,
the ambient sectional curvature can then become positive at second
order. We use the metric
\begin{equation}\label{finalmetric}
 g_{\epsilon}+s(h+\lambda k).
\end{equation}
The background cometric is given by \eqref{co} and the tensors
by \eqref{tensors}. Transverse minimization measures how much of
the gain on each torus survives when the minimizing plane moves.

On family~I, the tensor \(k\) oscillates twice around each frame
circle. Differentiation along the shrinking circle amplifies
the positive term in the Gauss equation. Lemma~\ref{bounded}
shows that the gain grows like \(\lambda^2/\epsilon^2\) while the
loss from minimization stays bounded.

On family~II, this gain vanishes at some frame angles. Here the
tensor \(h\) supplies the missing curvature. Symmetry reduces all
variations that can decrease the quadratic coefficient to a
totally geodesic \(S^3\times S^3\) for \(g_\epsilon+s h\).
Completing four squares gives the uniform positive bound
\eqref{positive}. We first take \(\lambda>0\) small enough to
preserve this bound up to a factor of two, then take \(\epsilon>0\)
small enough to obtain positivity on family~I. With both parameters
fixed, compactness gives the conclusion for all sufficiently small
nonzero \(s\).

\

\noindent{\bf Acknowledgements} This work was supported by the
National Key Research and Development Program of China (NKPs) [Grant
Number 2024YFA1013201], the Natural Science Foundation of Chongqing
(NSFCQ) [Grant Number CSTB2024NSCQ-LZX0040], the Special Project of
Chongqing Municipal Science and Technology Bureau [Grant Number
2025CCZ015].

\

\noindent{\bf Disclosure of AI assistance.}
GPT was used as an assistive tool for literature search
and proof development.
The authors take full responsibility for all content of this paper.

\section{The background}

We use \(R(X,Y)Z=\nabla_X\nabla_Y Z-\nabla_Y\nabla_X Z-
\nabla_{[X,Y]}Z\). The curvature numerator of an ordered pair
\((X,Y)\) is \(\langle R(X,Y)Y,X\rangle\).
Under a change of basis it is multiplied by the square of the
determinant.

Use \(\langle A,D\rangle=-\operatorname{tr}(AD)/2\) on skew matrices
and \((a\wedge b)c=\langle a,c\rangle b-\langle b,c\rangle a\).
Write \(a'\) for the imaginary part of an octonion, and \(a_e=\langle
a,e\rangle\). In the oriented orthonormal basis \(e=e_0,e_1,\ldots,e_7\)
the three-form of the imaginary cross product and the Cayley form are
\[
 \varphi=e^{123}+e^{145}+e^{167}+e^{246}-e^{257}-e^{347}-e^{356},
 \qquad \Phi=e^0\wedge\varphi+*_{7}\varphi .
\]
The \(e^{ijk}\) are exterior products of dual basis elements.
For \(u,v\in e^\perp\) set \(J_uv=u\times v\), and write \(L_u\)
for octonionic left multiplication. For bivectors put
\[
 D(a\wedge b)=\operatorname{Im}(b\bar a),\qquad
 C(a\wedge b)=a'\times b'.
\]
The identities
\begin{equation}\label{did}
\begin{gathered}
 D^*u=L_u,\qquad DD^*=4I,\qquad C^*u=J_u,\qquad CC^*=3I,\\
 \langle D(a\wedge b),D(c\wedge d)\rangle
 =\langle a\wedge b,c\wedge d\rangle+\Phi(a,b,c,d)
\end{gathered}
\end{equation}
follow by expanding the displayed forms on the basis, with \(J_ue=0\).
For example, \(D(e\wedge v)=v\) for imaginary \(v\), while
\(D(v\wedge w)=v\times w\) for imaginary \(v,w\).
Thus the entries of \(D^*D-I\) containing index zero give
\(\varphi\), and the other entries give \(*_7\varphi\) by the
seven terms displayed above.
In particular the projections onto the Lie algebras of
\(\operatorname{Spin}(7)\) and \(G_2\) in this representation are
\begin{equation}
 \Pi_s A=A-\tfrac14 L_{D(A)},\qquad
 \Pi_g A=\operatorname{pr}_{\Lambda^2 e^\perp}A-\tfrac13 J_{C(A)}.
 \label{proj}
\end{equation}
For clarity, the skew maps \(L_u\) satisfy
\(L_uL_v+L_vL_u=-2\langle u,v\rangle I\).
The \(21\) maps \(L_{e_j}L_{e_k}\), \(1\le j<k\le7\), are pairwise
orthogonal, perpendicular to all the \(L_u\), and span a Lie algebra by
this relation. Indeed a product of distinct generators of length
\(1,2,3\) or \(4\) has trace zero by conjugating by a suitable generator.
This Lie algebra is the infinitesimal normalizer of the seven-space
\(\{L_u\}\), since no nonzero \(L_u\) normalizes it. In fact, for
\(v\perp u\) the commutator \([L_u,L_v]=2L_uL_v\) is perpendicular
to this seven-space. We use the identity component of its closed
normalizer in \(SO(8)\), the spin representation of \(\operatorname{Spin}(7)\).
It preserves \(D^*D\), which is four times the orthogonal projection
onto this seven-space, and hence preserves \(\Phi\) by \eqref{did}.
Its stabilizer of
\(e\) has Lie algebra \(\ker C\) in \(\Lambda^2 e^\perp\).
An orthogonal transformation fixing \(e\) and preserving \(\Phi\)
preserves \(\varphi\), hence the imaginary cross product and the
octonion product. Conversely every octonion automorphism fixes \(e\)
and normalizes the subspace of left multiplications. It preserves
\(\Phi\) and the orientation since \(\Phi\wedge\Phi=14\,\mathrm{vol}_8\).
This proves
\eqref{proj} and gives the compact groups needed below.

Start with the normal homogeneous metric on \(SO(8)/SO(6)=M\), using
the above inner product. Apply left Cheeger deformations by
\(\operatorname{Spin}(7)\) and \(G_2\), in this order, at times \(2\) and \(6\), respectively.
The second action is isometric after the first deformation because
the automorphisms normalize the spin group and preserve its trace
metric. Call the result \(g_*\). Finally deform by the commuting frame circle at
time \(\epsilon^{-2}\) and denote the metric by \(g_\epsilon\).
A covector can be written uniquely as
\[
 \xi(\dot p,\dot q)=\langle X,\dot p\rangle+\langle Y,\dot q\rangle+
                   u\langle q,\dot p\rangle,\qquad X,Y\perp p,q.
\]
Its \(SO(8)\) moment is \(m=p\wedge X+q\wedge Y+u p\wedge q\).
The cometric is
\begin{equation}\label{co}
 g_\epsilon^{-1}(\xi,\xi)=|m|^2+2|\Pi_s m|^2+6|\Pi_g m|^2+
                      \epsilon^{-2}u^2.
\end{equation}
The right action of \(R\in O(2)\) on frames preserves this metric.
Indeed the transported covector has the same left moment \(m\),
since the frame action commutes with \(SO(8)\), and its value
\(-u\) on \(T\) changes by the factor \(\det R\).
If \(U_j=\xi_j^{\sharp_{g_\epsilon}}\), O'Neill's formula \cite{ON} gives
\begin{equation}\label{lb}
 \langle R(U_1,U_2)U_2,U_1\rangle
 \ \ge\ \tfrac14|[m_1,m_2]|^2+
 2|[\Pi_s m_1,\Pi_s m_2]|^2+54|[\Pi_g m_1,\Pi_g m_2]|^2 .
\end{equation}
Indeed, compose the submersions from the product of \(SO(8)\), the
two compact groups with the bi-invariant metrics scaled by \(1/2\)
and \(1/6\) respectively, and
the circle of metric \(\epsilon^2d\theta^2\). Explicitly, the map is
\[
 (g,a,b,\theta)\longmapsto R_\theta\bigl(bag\cdot(e_0,e_1)\bigr),
\]
where \(R_\theta\) denotes the frame rotation. At the identity in the
acting groups the horizontal lifts are the duals of the pulled back
covectors. Their first three components, translated to the identity, are
\(m,2\Pi_s m,6\Pi_g m\), using right translation in \(SO(8)\),
and the last is \(-u/\epsilon^2\).
Taking squared norms gives \eqref{co}. A group at time \(t\)
contributes \(t^3/4\) times the squared norm of the bracket of its
unscaled moments, which gives \eqref{lb}.

Write \(g_*=\pi^* b+\ell_*^2\eta^2\) for the orthogonal splitting,
with \(\eta(T)=1\). Thus
\begin{equation}\label{shrink}
 g_\epsilon=\pi^* b+\ell^2\eta^2,\qquad
 \ell^{-2}=\epsilon^{-2}+\ell_*^{-2}.
\end{equation}
The horizontal distribution is fixed, \(\ell^2=O(\epsilon^2)\), and
all positive-order derivatives of \(\ell^2\) are \(O(\epsilon^4)\) on
fixed compact coordinate patches. These assertions follow directly
from \eqref{co}.

\section{Flat tori and the transverse Hessian}

Describe a point of the tangent two-plane bundle by its base frame and
the two-plane of covectors which raises to it using \(g_\epsilon\).
We use this fixed bundle \(\mathcal P=\operatorname{Gr}_2(T^*M)\)
as the parameter space. We call a pair consisting of a frame and a
covector plane at that frame a mark. Thus \(\dim\mathcal P=13+2(13-2)=35\).
Suppose \(P,Q\) are orthogonal two-planes with orthonormal bases
\((p,x)\) and \((q,y)\), respectively. Choose the sign of \(y\), when
possible, so that
\[
 \Phi(p,q,x,y)=1.
\]
This says that \(W=P\oplus Q\) is a Cayley plane, with the indicated
orientation. At the frame \((p,q)\) take the two horizontal covectors
with moments \(A=p\wedge x\), \(D_0=q\wedge y\).
Allow an arbitrary simultaneous right rotation of the frame and of
these covectors. The associated tori are the frames obtained by moving
\(p,q\) independently on their two circles, then applying the fixed
frame rotation.

\begin{lemma}\label{flat}
The zero planes of \(g_\epsilon\) are precisely the data above with
one of the following two conditions.
\begin{enumerate}
\item[\rm I.] One of \(P,Q\) contains \(e\).
\item[\rm II.] \(W\subset e^\perp\).
\end{enumerate}
The corresponding tori are flat and totally geodesic and their angular
coordinate frames are parallel. The two families of marks are disjoint
compact embedded submanifolds of \(\mathcal P\), of dimensions \(13\)
and \(15\), respectively. In the covector description, the Hessian of the
curvature numerator is positive transverse to them, with a lower bound
independent of \(0<\epsilon\le 1\) in fixed local frames.
\end{lemma}

\begin{proof}
We first find the common zeros of the three brackets in \eqref{lb}.
At each step we also determine the kernel of the differential of
the bracket on the locus left by the preceding steps. Changing the
local basis of the covector plane multiplies each bracket by the
determinant of the change of basis. Thus neither its zero set nor
the kernel of its differential at a zero depends on this choice.

\smallskip\noindent\emph{The first bracket.}
In the splitting \(\mathbb R^8=\operatorname{span}(p,q)\oplus
\operatorname{span}(p,q)^\perp\), put \(Z_j=(X_j\ Y_j)\). Then
\[
 m_j=\begin{pmatrix}u_j J&-Z_j^t\\ Z_j&0\end{pmatrix},
 \qquad J=\begin{pmatrix}0&-1\\1&0\end{pmatrix}.
\]
The off-diagonal block of \([m_1,m_2]\) forces
\(u_1 Z_2-u_2 Z_1=0\). Independence forces \(u_1=u_2=0\). The same
argument applied to the differential gives \(du_1=du_2=0\) in the
linearized kernel. The other blocks require symmetry of both \(Z_1^t Z_2\)
and \(Z_1 Z_2^t\).

Here are details of the simultaneous diagonalization and its
linearization. Diagonalize a nonzero first matrix by singular value
decomposition. For distinct nonzero singular values, the two symmetry
equations force the second matrix to be diagonal in the same two
slots. For equal nonzero singular values the second matrix is supported
on that block and is symmetric, so one can diagonalize it by a common
rotation. For rank one, the second matrix has its first column on the
first axis and its second column perpendicular to that axis. A change
of the remaining basis completes the diagonalization. Independence now
implies that the span is the entire two-dimensional space of diagonal
matrices in these slots. We can therefore choose a combination with
distinct positive singular values. At a nearby
mark use that combination for the first matrix and diagonalize it
smoothly. The equations for the off-diagonal entries of the second
matrix have invertible coefficient matrix because the two singular
values have distinct squares. The entries outside the block are also
detected linearly. This reduces the pair to \(A,D_0\), with no
Cayley condition yet, and shows that the first bracket detects every direction
transverse to this reduction. Signs of singular vectors may be chosen
so that the change in the frame \((p,q)\) is a rotation.
The two rank-one lines in the diagonal span are intrinsic since a diagonal
matrix has rank one precisely when just one diagonal entry is nonzero.
Thus the supporting planes are determined up to interchange, even
when the original first matrix had repeated singular values.

\smallskip\noindent\emph{The spin bracket.}
Set \(n=x\bar p\) and \(m=y\bar q\). The skew map
\(\Pi_s A=A-L_n/4\) has absolute frequencies \(3/4\) on \(P\) and
\(1/4\) on \(P^\perp\), since \(L_n p=x\) and \(L_nx=-p\).
Thus commutation forces \(\Pi_s D_0\) to preserve \(P\), so \(L_m\)
preserves \(P\). Since \(mp\) is a unit vector of \(P\) perpendicular
to \(p\), it equals \(\pm x\), whence \(m=\pm n\). Conversely
\(m=\pm n\) makes \(L_n\) preserve both planes and commute with both
planar rotations. Choose the sign of \(y\) so that \(m=-n\).
By \eqref{did}, \(\langle n,m\rangle=-\Phi(p,q,x,y)\).

For the linearization take a curve with bracket \(O(t^2)\) within
the first zero set. The commutator with \((\Pi_s A)^2\) is then
also \(O(t^2)\). Since
\((\Pi_s A)^2=-I/16-\operatorname{pr}_P/2\), the off-diagonal
blocks of \(\Pi_s D_0\) relative to \(P\oplus P^\perp\) are
\(O(t^2)\). Thus \(mp=-x+O(t^2)\), or \(m=-n+O(t^2)\).
For fixed \(P\) the possibilities for \(Q\)
are exactly the complex lines in \(P^\perp\) for \(L_n\). Equivalently
one chooses a unit \(q\in P^\perp\) and sets \(y=-nq\).
The linearized equality just obtained is exactly tangency to this graph.

\smallskip\noindent\emph{The \(G_2\) bracket.}
For the last bracket, the projection of a nonzero imaginary simple
bivector \(a\wedge b\), after normalizing the pair, is
\[
 J_v(\operatorname{pr}_{\operatorname{span}(a,b)}-I/3),\qquad
 v=a\times b ,
\]
on \(e^\perp\), and has kernel \(\mathbb Rv\) there. Indeed \(J_v\)
rotates \(a\) to \(b\) and is a complex structure on
\(v^\perp\cap e^\perp\). Two commuting such projections have the same
kernel line, since each preserves the kernel of the other and a skew
map vanishes on an invariant real line. Their complex line
projections in \(v^\perp\) then commute, so the lines coincide or are
orthogonal. Apply this to \(p'\wedge x'\) and \(q'\wedge y'\).
If either vanishes we obtain I. If both are nonzero, the projected
planes cannot coincide since the projection of \(W\) has dimension
at least three. Orthogonality of the projected planes implies
\(P\perp e\) or \(Q\perp e\). In the latter case
\[
 x\bar p=p'\times x'+p_e x'-x_e p'=-q\times y .
\]
The cross products are parallel, so \(p_e x'-x_e p'=0\), and therefore
\(p_e=x_e=0\). This gives II. Conversely the projections commute in
both cases.

To check the differential in I, assume \(e\in P\). Here we may
rotate the auxiliary oriented basis of \(P\) without changing the
bivector \(A\). Use \(p(t)=\operatorname{pr}_{P(t)}e/
|\operatorname{pr}_{P(t)}e|\) and complete it to the oriented basis
\((p(t),x(t))\). Thus \(p(0)=e\) and \(\dot p\perp P\).
Then \(\Pi_g A=0\),
and \(\Pi_g D_0\) has kernel \(\mathbb R x\) in \(e^\perp\).
The derivative of \(\Pi_g A\) maps \(x\) to \(-2\dot p/3\). Applying
the linearized commutator to \(x\) gives \(\dot p=0\). In the usual
description of a variation of \(P\) by a map \(P\to P^\perp\),
this says that the map kills \(e\), exactly tangency to \(e\in P\).
The choice of the marked point on the circle is unrestricted.

In II the simple kernel lines of the two projected maps agree to
first order if the bracket vanishes to first order. Indeed the second
map takes a unit kernel vector of the first to a vector perpendicular
to that vector, and the first map is uniformly invertible there.
The projected bivector lengths are stationary at length one. Thus
\(p'\times x'=-q'\times y'\) to first order. Subtracting from the
spin equation gives
\[
 \dot p_e x-\dot x_e p=-(\dot q_e y-\dot y_e q).
\]
All four coefficients vanish. These are exactly the tangency
conditions in II. Indeed, for imaginary orthonormal \(p,q,x\)
the equation \(y=-(x\bar p)q\) gives
\(y_e=-\langle p\times q,x\rangle\). Thus one chooses \(p\in S^6\),
then \(q\in S^5\) orthogonal to \(p\), then \(x\) on the unit
three-sphere in the imaginary complement of \(p,q,p\times q\).
These are regular constraints. The two circle positions are already
included in \(p,q\). Adding the frame rotation gives dimension
\(6+5+3+1=15\).

In I the line \(P\cap e^\perp\) contributes six parameters, and
the complex line \(Q\subset P^\perp\) contributes four. Including
the two circle positions and the frame rotation gives
\(6+4+2+1=13\). These parameter spaces are compact. The rank-one
lines recovered in the first step and the local smooth
diagonalization give smooth inverse coordinates up to the discrete
choices of signs and interchange. These choices only reparametrize
the same local family. This proves embeddedness and disjointness.

\smallskip\noindent\emph{Sufficiency and the Hessian.}
The bivectors \(A,D_0\), their two projections, and their linear
combinations preserve \(P,Q\) in both cases. Their restrictions to
these planes are constant rotations as the two angles vary.
For instance, by \eqref{co} the two covectors raise to the angular
vectors multiplied by the respective matrices
\[
 S_{\rm I}=\tfrac12\begin{pmatrix}5&1\\1&13\end{pmatrix}
 \quad(e\in P),\qquad
 S_{\rm II}=\tfrac12\begin{pmatrix}13&5\\5&13\end{pmatrix}.
\]
Here the spin moments use \(D(A)=-D(D_0)\), and the last group
has \(\Pi_g A=0\) in I and \(C(A)=-C(D_0)\) in II.
Both matrices are constant and invertible. Every angular tangent vector
generates a geodesic in the torus. Indeed the geodesic with the
corresponding horizontal initial vector in the product of groups
used for \eqref{lb} stays horizontal, and the projected exponential
curves rotate the two circles at constant speeds. This only uses
commutation of the restrictions to each supporting plane.
Thus the tori are flat and totally geodesic, and the Gauss equation
gives zero ambient curvature on their tangent planes.

At a common zero the Hessian of each squared bracket norm is twice
the squared norm of its differential. The preceding calculations
show that the common kernel is precisely the tangent space of the
corresponding family. The right side of \eqref{lb} is independent of
\(\epsilon\) in fixed covector frames. On the compact unit normal
bundles its Hessian therefore has a positive minimum, using finitely
many local frames on relatively compact patches. The difference in
\eqref{lb} is nonnegative and vanishes at every such mark, so its
Hessian there is positive semidefinite. This proves the uniform bound.
\end{proof}

\section{Two horizontal tensors}

For a tangent vector at \((p,q)\), now denote by \(X,Y\) its two
components after projecting each one orthogonally to
\(\operatorname{span}(p,q)^\perp\) in \(\mathbb R^8\). In particular all
the quadratic forms below annihilate the frame-circle direction.
Use the complex bilinear extension of the real inner product. Put
\begin{align*}
 z&=p_e+iq_e,\qquad Z=X+iY,\qquad
 \alpha=\langle e,Z\rangle,\qquad \beta=\Phi(p,q,e,Z),\\
 \Omega&=\Phi(p,q,X,Y),\qquad H=|X|^2+|Y|^2,\\
 \Omega_0&=(1-|z|^2)\Omega-\operatorname{Im}(\bar\alpha\beta),\\
 H_0&=(1-|z|^2)H-|\alpha|^2-|\beta|^2.
\end{align*}
Define the symmetric tensors by polarization of the quadratic forms
\begin{equation}\label{tensors}
\begin{aligned}
 L&=\frac{194\,\Omega_0-65\,H_0}{1296},&
 h&=p_e L,\\
 \mathcal Q&=\langle Z,Z\rangle+i z^2\Omega+\alpha\beta,&
 k&=\operatorname{Re}\mathcal Q .
\end{aligned}
\end{equation}
The right frame rotation through \(\theta\) multiplies \(z,Z,\alpha,\beta\)
by \(e^{i\theta}\), and preserves \(\Omega,H\). It fixes \(L\) and
multiplies \(\mathcal Q\) by \(e^{2i\theta}\). The reflection
\((p,q)\mapsto(p,-q)\) replaces \(\alpha,\beta\) by
\(\bar\alpha,-\bar\beta\), preserving \(\operatorname{Im}(\bar\alpha\beta)\)
and \(\Omega\). Thus \(L\) is invariant under the full right
\(O(2)\) action. All the tensors are invariant under \(G_2\).

Choose an adapted frame on a torus of Lemma~\ref{flat}, with
\(\Phi(p,q,x,y)=1\). On its angular vector \((X,Y)=(l x,m y)\)
one has \(\Omega=lm\). In I take \(e\in P\). If \(e\in Q\), replace
\((p,q,x,y)\) by \((q,-p,y,-x)\), interchange the two angular
parameters and increase the frame angle by \(\pi/2\). This represents
the same torus using only a rotation. Write \(e=c p+d x\),
\(c^2+d^2=1\). Then \(z=c\), \(\alpha=dl\), \(\beta=i d m\),
so \(\Omega_0=H_0=0\) and \(i z^2\Omega+\alpha\beta=i lm\).
In II the quantities \(z,\alpha,\beta\) are
zero, since a Cayley plane has the property
\(\Phi(W,W,W,W^\perp)=0\). This property also follows from
\eqref{did} by differentiating the equality case
\(\Phi(p,q,x,y)=1\) on the space of orthonormal frames.
On the torus \(\mathcal T\) with frame rotation \(\theta\) we obtain
\begin{equation}\label{restrictions}
 h|_{T\mathcal T}=0,\qquad
 \mathcal Q|_{T\mathcal T}=
 e^{2i\theta}
 \begin{cases}
 l^2-m^2+i lm &\text{in I},\\
 l^2-m^2 &\text{in II}.
 \end{cases}
\end{equation}
In particular \(h,k\) and their Lie derivatives along \(T\) have
parallel restrictions in the angular coordinates, and
\((\mathcal L_T h)|_{T\mathcal T}=0\). In I the diagonal entries of
the matrix of \(\mathcal L_T k\) are \(-2\sin(2\theta),2\sin(2\theta)\)
and its off-diagonal entry is \(-\cos(2\theta)\), obtained by
differentiating \(-\tfrac12\sin(2\theta)\). In II only the
off-diagonal entry changes, to zero. Thus in these coordinates
\begin{equation}\label{det}
 -\det((\mathcal L_T k)|_{T\mathcal T})=
 4\sin^2(2\theta)+
 \begin{cases}
 \cos^2(2\theta)&\text{in I},\\
 0&\text{in II}.
 \end{cases}
\end{equation}

\section{Estimates uniform in the circle length}

For \(0\le\lambda\le1\) put \(j=h+\lambda k\) and deform the metric to
\(g_\epsilon+s j\). Use local frames of the covector planes, raised
by \(g_\epsilon\) throughout the variation in \(s\). Choose these
frames so that at the central flat mark their dual vectors are the
angular coordinate vectors \(U,V\) above. Such covectors can be chosen
smoothly in local patches independent of \(\epsilon\), since the
angular vectors are horizontal and the base metric \(b\) is fixed.
Let \(N\) be the curvature numerator on the resulting two vectors.
All estimates on normal coordinates below are on a finite cover by
relatively compact patches, with fixed smooth auxiliary metrics.

Choose tubular neighborhoods of the two families in \(\mathcal P\)
using a fixed auxiliary metric. At a mark on a family write \(v\)
for normal coordinates in its fiber disk. At fixed \(\epsilon\),
smoothness on the finite cover gives a Taylor expansion uniform
in the central mark and in \(0\le\lambda\le1\),
\begin{equation}\label{tay}
 N(v,s)=A_\epsilon(v,v)+2s B_\epsilon(j)(v)+s^2 C_\epsilon(j)
           +O_\epsilon((|v|+|s|)^3).
\end{equation}
Indeed the background curvature is nonnegative with value zero
at the center. The induced metric on the fixed torus has constant
angular coefficients for all \(s\) by \eqref{restrictions}. Its
Gaussian curvature vanishes, and the second fundamental form is
zero at \(s=0\), so the linear coefficient in \(s\) is zero by the
Gauss equation. Since \(\partial_s N|_{s=0}\) vanishes identically
on each family, its differential \(2B_\epsilon(j)\) annihilates
the tangent space of the family. The same holds in either argument
of the background Hessian \(2A_\epsilon\). For \(v=s w\), the
coefficient of \(s^2\) is
\(A_\epsilon(w,w)+2B_\epsilon(j)(w)+C_\epsilon(j)\). Its minimum is
\begin{equation}\label{min}
 M_\epsilon(j)=C_\epsilon(j)-
 B_\epsilon(j)A_\epsilon^{-1}B_\epsilon(j)^t .
\end{equation}
Here \(A_\epsilon\ge c_0 I\) on the normal spaces for a uniform
\(c_0>0\) by Lemma~\ref{flat}. The minimum is attained at
\(w=-A_\epsilon^{-1}B_\epsilon(j)^t\). Equivalently we can minimize
over the quotient by the tangent space to the family. A smooth
change of basis only multiplies the quadratic term by the squared
determinant at the center, since all terms of lower order vanish.
Hence the minimum is independent of the transverse disk and the
extension of the chosen central basis.

\begin{lemma}\label{bounded}
The mixed coefficients \(B_\epsilon(h)\) and \(B_\epsilon(k)\) are
uniformly bounded. Moreover
\begin{equation}\label{uniform}
 M_\epsilon(h+\lambda k)
 =M_\epsilon(h)-\frac{\lambda^2}{4\ell^2}
       \det((\mathcal L_T k)|_{T\mathcal T})+O(\lambda),
\end{equation}
where \(|M_\epsilon(h)|\) and the constant in \(O(\lambda)\) are
bounded independently of the mark and \(0<\epsilon\le1\).
\end{lemma}

\begin{proof}
Write \(\mathrm{II}'\) for the derivative of the second fundamental
form of a fixed flat torus, and subscript \({\rm hor}\) for its
horizontal projection. Use local invariant horizontal lifts \(E_i\)
of the angular fields along the torus. Such lifts exist over small
base patches since the torus is horizontal and \(\pi\) restricts
locally to an immersion. The Koszul formula gives
\[
 \langle \mathrm{II}'_{ij},T\rangle
   =-\tfrac12(\mathcal L_T j)(E_i,E_j),\qquad
 |(\mathrm{II}'_{ij})_{\rm hor}|=O(1).
\]
For the first formula, \([T,E_i]=0\), the vertical metric and
horizontal distribution are fixed in \(s\), and the vertical
bracket contribution is independent of \(s\). For the second, the
horizontal metric, its inverse and all derivatives needed in Koszul
are uniformly bounded. Since the torus has constant coefficients,
the angular tangential connection vanishes on it. The Gauss
equation therefore gives
\[
 C_\epsilon(j)
 =-\frac1{4\ell^2}\det((\mathcal L_T j)|_{T\mathcal T})
    +|(\mathrm{II}'_{12})_{\rm hor}|^2
    -\langle(\mathrm{II}'_{11})_{\rm hor},
                 (\mathrm{II}'_{22})_{\rm hor}\rangle .
\]
The last two terms are a bounded quadratic form in the coefficients
of \(j\). By \eqref{restrictions} the vertical determinant equals
\(\lambda^2\det((\mathcal L_T k)|_{T\mathcal T})\).

To bound \(B_\epsilon\), first vary the point and the horizontal
plane using fixed invariant horizontal fields. The first \(s\)-derivative
of the horizontal curvature and its first derivatives in these
variables are \(O(1)\). For details, write in invariant local lifts
\(E_i\) the horizontal metric \(b_{ij}+s j_{ij}\) and
\([E_i,E_j]=-F_{ij}T\) for commuting base coordinate fields, with
\(F=d\eta\). The horizontal Koszul coefficients of
\(\nabla^s_{E_i}E_j\) use only the horizontal inverse and the horizontal
derivatives of these entries. The vertical coefficient along \(T\) is
\[
 -\tfrac12 F_{ij}-\tfrac{s}{2\ell^2}Tj_{ij},\qquad
 2\langle\nabla^s_{E_i}T,E_j\rangle_s
    =s Tj_{ij}+\ell^2 F_{ij}.
\]
The same second formula holds for \(\nabla^s_T E_i\).
In the horizontal curvature the vertical coefficient in the first
formula can only multiply a term of the second formula, since
derivatives of a coefficient of \(T\) have zero horizontal pairing.
In particular, the term of order \(s\ell^{-2}\) is paired at
first order with a term of order \(\ell^2\). The bracket term
\(-\nabla^s_{[E_i,E_j]}E_k\) uses \(F_{ij}\nabla^s_T E_k\)
and has bounded horizontal pairing as well. This proves the
claimed bounds, including their first derivatives.

More explicitly, if \(V_{ij}\) is the coefficient of \(T\) above
and \(P_{kl}=\langle\nabla^s_{E_k}T,E_l\rangle_s\), then
\[
 \left.\partial_s(V_{ij} P_{kl})\right|_0
 =-\tfrac14\bigl((Tj_{ij})F_{kl}+F_{ij}(Tj_{kl})\bigr).
\]
The cancellation thus persists under differentiation in the point.

For a vertical tilt we return to angular fields \(E_i\) along the
torus. The covector \(\eta\) raises to \(\ell^{-2}T\). Differentiating
the Codazzi equation at \(s=0\) gives
\begin{align*}
 \left.\partial_s\right|_0
 \langle R^s(E_i,E_j)E_k,T\rangle_s
 &=-\langle\mathrm{II}'_{jk},\nabla_{E_i}T\rangle
    +\langle\mathrm{II}'_{ik},\nabla_{E_j}T\rangle .
\end{align*}
Indeed the induced angular connection is zero for every \(s\),
the unperturbed second fundamental form vanishes, and the angular
derivatives of \(\langle\mathrm{II}'_{jk},T\rangle\) vanish by
\eqref{restrictions}. At \(s=0\), Koszul and \eqref{shrink} give
\[
 \ell^{-2}\nabla_{E_i}T
 =\tfrac12\bigl(F(E_i,\cdot)\bigr)^{\sharp_b,{\rm hor}}
  -\tfrac12 E_i(\ell_*^{-2})T.
\]
Both terms have uniformly bounded pairing with \(\mathrm{II}'_{jk}\)
by the first display of this proof. By the curvature symmetries,
the differentiated curvature is uniformly bounded when one entry
is \(\ell^{-2}T\) and the other three are angular vectors tangent
to the flat torus.

To see that these estimates cover all directions, write a moving
covector locally as \(\pi^*\alpha+t\eta\). Its dual is
\((\alpha^{\sharp_b})^{\rm hor}+t\ell^{-2}T\). At a flat mark
\(t=0\), so its first derivative contributes just the derivative of
the horizontal lift and the tilt \(\dot t\,\ell^{-2}T\).
This proves the asserted bounds on \(B_\epsilon\).
Since \(B_\epsilon\) is linear in \(j\) and
\(\|A_\epsilon^{-1}\|\le c_0^{-1}\), the change in the subtracted
term in \eqref{min} from \(h\) to \(h+\lambda k\) is \(O(\lambda)\).
The same bound holds for the change in the horizontal part of
\(C_\epsilon\). This proves \eqref{uniform} and the bound on
\(M_\epsilon(h)\).
\end{proof}

\section{The second family}

For this family we prove the bound
\begin{equation}\label{positive}
 M_\epsilon(h)\ \geq\ \frac{15607}{16000\cdot36^2}>0
\end{equation}
in the angular frame for every \(\epsilon>0\). The proof uses only
the background submersion bound and a calculation on a fixed
six-dimensional submanifold.

\subsection{The symmetry reduction}

Use an adapted frame in II. The three vectors \(p,q,x\) are
orthonormal and imaginary with \(x\perp p\times q\). Put
\[
 u=p\times x,\quad v=p\times q,\quad w=p\times y .
\]
All such marked frames are equivalent by octonion automorphisms.
Indeed \(e,p,q,pq\) span a quaternion algebra and a unit \(x\) in
its orthogonal complement gives a Cayley--Dickson basis.
The multiplication rule in this basis is
\[
 (a+bx)(c+dx)=(ac-\bar d b)+(da+b\bar c)x
\]
for quaternionic \(a,b,c,d\). To see this, use \(xa=\bar a x\).
For imaginary \(a\) the Clifford relation gives
\(a(dx)=-x(a\bar d)=(da)x\), and the identity extends by linearity.
Anticommutation with imaginary \(c\) gives \((bx)c=(b\bar c)x\).
Finally,
\(\langle (bx)(dx),a\rangle=-\langle bx,a(dx)\rangle
=\langle-\bar d b,a\rangle\).
This projection has norm \(|b||d|\), so it is the entire product.
In particular \(y=-(p x)q=(pq)x\). Sending one such basis to
another preserves multiplication, so we may calculate at
\begin{equation}\label{coords}
 p=e_1,\quad q=e_2,\quad x=e_4,\quad y=-e_7,\qquad
 u=e_5,\quad v=e_3,\quad w=e_6 .
\end{equation}
The angular vectors are \(U=(x,0)\), \(V=(0,y)\).

Take independent signs \(s_p,s_q,s_x\), set \(s_y=s_p s_q s_x\),
and act by the octonion automorphism changing the signs of
\(p,q,x\) accordingly. The signs on \(u,v,w\) are
\(s_p s_x,s_p s_q,s_p s_y\). Compensate by the right frame action
\(\operatorname{diag}(s_p,s_q)\). This finite group fixes the marked
frame and plane, and both angular vectors transform with character
\(s_p s_x\). The tensor \(h\) transforms with character \(s_p\).

Work in the tangent space of the bundle of marked planes modulo
the tangent space of II. The sign group preserves both spaces.
Since its determinant on the marked plane has absolute value one,
the transformation law after \eqref{min} shows that \(A_\epsilon\)
is invariant and \(B_\epsilon(h)\) transforms by \(s_p\).
Distinct sign characters are orthogonal for \(A_\epsilon\), and
the unique minimizing vector in \eqref{min} has character \(s_p\).
Every class of this character has a representative of the same
character, by averaging any representative against \(s_p\).
We now list these representatives.
\begin{itemize}
\item For \(n\in\{x,y,e,u,v,w\}\) the characters of \((n,0)\)
and \((0,n)\) are \(s_p s_n\) and \(s_q s_n\), where \(s_e=1\).
The frame generator has character \(s_p s_q\). The only base
velocities of character \(s_p\) are therefore spanned by \((e,0)\)
and \((0,v)\). The second is the base velocity of a curve of marks
in II with \(p,x\) fixed and
\[
 q(t)=q\cos t+v\sin t,\qquad
 y(t)=(p q(t))x=y\cos t-w\sin t .
\]
Its entire velocity has character \(s_p\). Subtracting the
corresponding multiple of this velocity, including the plane
motion, leaves base velocity \((r e,0)\). We represent this by
varying \(p\) in the circle spanned by \(p,e\) with \(U,V\) fixed.
\item The infinitesimal variation of each angular vector is
taken modulo the marked plane. A component in either variation
can contribute only when its target character is
\(s_p(s_p s_x)=s_x\), since a plane variation at a fixed point
is a linear map from the plane to the quotient by the plane.
The only targets are \((u,0)\) and \((0,w)\) for each of \(U,V\).
\item Changing \(x\) to \(\cos t\,x+\sin t\,u\) at fixed \(p,q\)
changes \(y\) to \(\cos t\,y-\sin t\,w\), by \eqref{coords}.
This gives the tangent direction
\((\delta U,\delta V)=((u,0),(0,-w))\), so the last of the
four components may be omitted.
\end{itemize}
Raising covectors with \(g_\epsilon\) is an equivariant bundle
isomorphism, so we may use either tangent or covector planes.

At a frame rotated by \(\theta\) the perturbation, transported back
to the adapted frame, is
\(\cos\theta\,p_eL-\sin\theta\,q_eL\). The two terms have different
sign characters \(s_p,s_q\). Formula \eqref{min} applies to their
span since both tensors vanish tangentially on II. A sign change
of just one term preserves the minimum, so their mixed term in
this quadratic form is zero. Their two coefficients are
equal. In fact the interchange of \(p,q\) and \(x,y\) is realized by
an octonion automorphism, since the new triple \(q,p,y\) is again
adapted and its fourth vector is \(x\). Compose with the right frame
interchange. This preserves the marked plane, interchanges the
angular vectors and interchanges \(p_eL,q_eL\). It suffices to
compute at the adapted frame for \(h=p_eL\).

\subsection{The fixed product of three-spheres}

At the reference mark put \(i=p,\ j=x,\ k=ij=u\) and write
\(\mathbb H=\operatorname{span}(e,i,j,k)\), with \(e=1\).
Through the end of Section~6, the letters \(i,j,k\) in quaternion
expressions denote these units. Choose the
Cayley--Dickson unit \(l=q\) so
\[
 q=l,\qquad y=-k l,\qquad w=-j l .
\]
The octonion automorphism \(\sigma\) fixing \(\mathbb H\) and
negating \(\mathbb H l\), followed by the right frame reflection
\(\operatorname{diag}(1,-1)\), is the sign element
\((s_p,s_q,s_x)=(1,-1,1)\). It preserves both \(g_\epsilon\) and \(h\).
Its fixed set is
\[
 \mathcal N=S(\mathbb H)\times S(\mathbb H l).
\]
This is a totally geodesic submanifold for every \(g_\epsilon+s h\)
with \(|s|\) small. The frame generator changes sign under the
involution, so the tangent space of \(\mathcal N\) is horizontal.
The base displacement \((e,0)\) and all the tilt directions
\((u,0),(0,w)\) retained above are tangent to \(\mathcal N\).
Indeed the base curve and both varying vectors just described
can all be taken inside \(\mathcal N\).
The fixed subspace of a cotangent space identifies with the
intrinsic cotangent space by restriction, and the cometric on it
is the intrinsic cometric. It follows that the intrinsic calculation
on \(\mathcal N\) includes every direction needed for the full
minimum in \eqref{min}.

At \((p,b l)\) with \(p,b\) unit quaternions, use round covector
representatives \((X,(b\beta)l)\) with \(X\perp p\) and \(\beta\)
imaginary. For the remainder of the calculation put
\[
 \alpha=X\bar p,\qquad a=\bar pX,\qquad
 D(\xi)=\alpha-\beta,\qquad E(\xi)=\alpha-a-\beta .
\]
Here \(\xi\) is the covector represented by \((X,\beta)\).
The symbol \(D(\xi)\) denotes a quaternionic moment in this subsection,
distinct from the octonionic map of \eqref{did}. The induced cometric is
\begin{equation}\label{quat}
 g_\epsilon^{-1}(\xi,\xi)=
 2|X|^2+5|\beta|^2+\tfrac12|D(\xi)|^2+|E(\xi)|^2 .
\end{equation}
Indeed the circle component is zero, and the two summands of \(m\)
have octonionic \(D\)-images
\(\alpha,\beta\) and \(C\)-images \((\alpha-a)/2,\beta\), respectively.
For the first \(C\)-image use \(p'\times X'=(X\bar p-\bar p X)/2\).
For the second use \(((b\beta)l)\overline{b l}=\beta\).
Thus the spin term in \eqref{co} is
\[
 2(|X|^2+|\beta|^2)-\tfrac12|\alpha+\beta|^2
 =|X|^2+|\beta|^2+\tfrac12|\alpha-\beta|^2.
\]
Writing \(c=(\alpha-a)/2\), we have
\(\left|\operatorname{pr}_{\Lambda^2 e^\perp}m\right|^2
=|p'\wedge X'|^2+|\beta|^2=|c|^2+|\beta|^2\).
The last nonzero group term is
\(6(|c|^2+|\beta|^2)-2|c+\beta|^2=|2c-\beta|^2+3|\beta|^2\).
This proves \eqref{quat}.

There is a useful independent submersion description of \eqref{quat}.
Start with round metrics of weights \(1/2,1/5\) on the two unit
quaternion spheres. Deform first by
\((p,b)\mapsto(gp,bg^{-1})\) at time \(1/2\), then by
\((p,b)\mapsto(hp h^{-1},bh^{-1})\) at time \(1\).
Both acting groups are unit quaternions with the unit round
bi-invariant metric before scaling. The second action normalizes
the first by conjugation and preserves the initial metric, hence
is isometric after the first deformation. The composite submersion is
\[
 \mathcal F(p,b,g,h)=(hgp h^{-1},\,b g^{-1}h^{-1}).
\]
Here \(h\) as a group variable denotes a unit quaternion.
At \(g=h=1\) the infinitesimal actions of \(z\in\operatorname{Im}
\mathbb H\) are \((zp,-bz)\) and \((zp-pz,-bz)\), so their
moments are \(D(\xi),E(\xi)\), respectively. This recovers
\eqref{quat} by duality. The horizontal lifts at the two identities
have components
\begin{equation}\label{lift}
 (2X,5b\beta,D(\xi)/2,E(\xi)).
\end{equation}

\subsection{The variation and the angular frame}\label{angular-frame}

The reference frame is \(p=i,\ b=1\). The two angular round
covectors are \((j,0)\), \((0,-k)\) in \((X,\beta)\) notation.
By \eqref{quat} their cometric matrix \(S\) and the angular
metric \(G\) are
\[
 S=\frac12\begin{pmatrix}13&5\\5&13\end{pmatrix},\qquad
 G=S^{-1}=\frac1{72}\begin{pmatrix}13&-5\\-5&13\end{pmatrix},
 \qquad \det S=36.
\]
For calculations we raise the angular covectors with the background
metric. The resulting two vectors are the angular frame multiplied
by \(S\). The curvature numerator in this raised frame is \(36^2\)
times the one in the angular frame. This relation holds for the
entire quadratic term in \eqref{tay} because the constant and linear
terms vanish.

Write \(f=\operatorname{Re}p\), so \(h=fL\). On the torus,
\(f=0\) and the angular matrix of \(L\) is constant, equal to
\[
 \frac1{1296}\begin{pmatrix}-65&97\\97&-65\end{pmatrix}
       =2G\begin{pmatrix}0&1\\1&0\end{pmatrix}G .
\]
Thus its matrix \(\widehat L\) in the raised frame is
\(\left(\begin{smallmatrix}0&2\\2&0\end{smallmatrix}\right)\).
This is the reason for the coefficients in \eqref{tensors}.
The derivative of the second fundamental form on angular vectors is
\(-\tfrac12 L|_{T\mathcal T}\otimes\operatorname{grad} f\)
by Koszul. In the raised frame the pure \(s^2\) coefficient is therefore
\begin{equation}\label{fixed}
 -\tfrac14\det(\widehat L)|df|^2=|df|^2=\tfrac52 .
\end{equation}
Here \(df\) has round representative \((1,0)\) at \(p=i\),
so \eqref{quat} gives the last equality.

For any smoothly moving pair \(U_1,U_2\) starting at the raised
frame, set \(M_{ij}=\operatorname{Hess} f(U_i,U_j)\) in the background
metric. The differential in the point and plane of the first
curvature variation is
\begin{equation}\label{mixedformula}
 -\tfrac12\operatorname{tr}\bigl(\operatorname{adj}(\widehat L)
                \,\dot M\bigr)=2\dot M_{12}.
\end{equation}
To verify the formula, write \(X=U_1\), \(Y=U_2\) and \(H=fL\).
If \(\mathcal D\) denotes the derivative of the connection in this
metric direction, differentiating the Koszul formula gives
\[
 2\langle\mathcal D_XY,Z\rangle
 =(\nabla_X H)(Y,Z)+(\nabla_Y H)(X,Z)-(\nabla_Z H)(X,Y).
\]
Using \(\partial_s R^s(X,Y)Z|_0=(\nabla_X\mathcal D)(Y,Z)
-(\nabla_Y\mathcal D)(X,Z)\), we obtain at fixed \(X,Y\)
\[
 \left.\partial_s N\right|_0
 =H(R(X,Y)Y,X)+(\nabla^2_{X,Y}H)(Y,X)
 -\tfrac12(\nabla^2_{X,X}H)(Y,Y)
 -\tfrac12(\nabla^2_{Y,Y}H)(X,X),
\]
where \(\nabla^2_{X,Y}H=(\nabla_X\nabla_Y-\nabla_{\nabla_XY})H\).
The first term is \(O(\delta^2)\) along a smooth displacement
with parameter \(\delta\), since both \(f\) and \(R(X,Y)Y\)
vanish on the central totally geodesic flat torus.
In the product rule, \(df\) on a tangent
argument and the purely tangential first derivatives of \(L\) both
vanish there. The purely tangential second derivatives of \(L\)
also vanish, since its restriction is parallel and the torus is
totally geodesic. Thus only the Hessian of \(f\) contributes to
the differential. As \(\operatorname{Hess}f\) vanishes on pairs of
tangent vectors to the torus, differentiating in \(\delta\) gives
\[
 \widehat L_{12}\dot M_{12}
  -\tfrac12\widehat L_{22}\dot M_{11}
  -\tfrac12\widehat L_{11}\dot M_{22}=2\dot M_{12}.
\]
This proves \eqref{mixedformula} for simultaneous motion of the
point and plane.

\subsection{Four squares control the moving plane}\label{four-squares}

Use a displacement parameter \(\delta\), with real variables
\(r,\xi,\eta_1,\zeta,\omega\), and take
\begin{align*}
 p_\delta&=i\cos(\delta r)+\sin(\delta r),\qquad b=1,\\
 (X_1,\beta_1)&=(j+\delta\xi k,-\delta\eta_1 j),\\
 (X_2,\beta_2)&=(\delta\zeta k,-k-\delta\omega j).
\end{align*}
These covectors represent the base displacement and the four
allowed tilts before removing the redundant tangent direction.
Indeed the target spaces of the tilt maps are the two lines of
\(u=k,\ w=-j l\), with background raising an equivariant
isomorphism on their sum. The simultaneous infinitesimal angular
change in the supporting planes has \(\xi=-\omega\) and
\(r=\eta_1=\zeta=0\). Put \(m=\xi+\omega\) and
\[
 a_0=r-m+\eta_1+\zeta,\qquad b_0=\eta_1-2m+4\zeta .
\]
Denote the two quaternionic moments of column \(i\) by \(D_i,E_i\).
To first order in \(\delta\) they are
\begin{align*}
 D_1&=k+\delta(r-\xi+\eta_1)j+O(\delta^2),
 &D_2&=k+\delta(\omega-\zeta)j+O(\delta^2),\\
 E_1&=2k+\delta(\eta_1-2\xi)j+O(\delta^2),
 &E_2&=k+\delta(\omega-2\zeta)j+O(\delta^2).
\end{align*}
The norms of the first derivatives of the two cross products
\(D_1\times D_2\), \(E_1\times E_2\) are \(|a_0|,|b_0|\).
The first two sphere wedges in \eqref{lift} give the terms in
\(\zeta,\eta_1\) below. Applying the submersion inequality to
\eqref{lift} therefore bounds the background quadratic coefficient
in the raised frame from below by
\begin{equation}\label{cost}
 8\zeta^2+125\eta_1^2+\tfrac18 a_0^2+b_0^2 .
\end{equation}
In fact a round metric of weight \(1/t\) gives \(t^3\) times
the squared area of the round covector representatives. On the
unit quaternion group the Lie bracket is twice the cross product,
which gives the same factor for each group term.

It remains to compute \(\dot M_{12}\). The lifted function \(f\)
under the two submersions is \(\operatorname{Re}(gp)\), because
the final conjugation has no effect on real parts. A submersion
identifies the Hessian of a function on horizontal lifts with the
Hessian downstairs. With \eqref{lift} this gives
\begin{align*}
 M_{12}={}&-f\bigl(4\langle X_1,X_2\rangle+
                \tfrac14\langle D_1,D_2\rangle\bigr)
           +\operatorname{Re}(D_1X_2+D_2X_1).
\end{align*}
The first two terms are the Hessians of linear functions on the
two round spheres \(p,g\), and the last two are the mixed
derivatives. The derivatives of the two real products are
\(-\zeta\) and \(-\xi-\omega+\zeta\), respectively. It follows that
\[
 2\dot M_{12}=-r/2-2m
       =-a_0/2+5b_0/4-3\eta_1/4-9\zeta/2.
\]
By \eqref{fixed}, \eqref{mixedformula} and \eqref{cost}, the coefficient
of \(s^2\) in the raised frame along \(\delta=s\) is at least
\begin{equation}\label{four-square-polynomial}
 Q_4(r,m,\eta_1,\zeta)=
 \frac52+8\zeta^2+125\eta_1^2+\frac{a_0^2}{8}+b_0^2
 -\frac{a_0}{2}+\frac{5b_0}{4}-\frac{3\eta_1}{4}-\frac{9\zeta}{2}.
\end{equation}
The change from \((r,m,\eta_1,\zeta)\) to \((a_0,b_0,\eta_1,\zeta)\)
has determinant \(-2\). Completing the four independent squares gives
\begin{equation}\label{raised-bound}
 36^2 M_\epsilon(h)\ \geq\ \min Q_4
 =\frac52-\frac12-\frac{25}{64}-\frac9{8000}-\frac{81}{128}
 =\frac{15607}{16000}>0 .
\end{equation}
Division by \(36^2\) proves \eqref{positive}. No estimates on
the omitted nonnegative submersion terms are needed.

\subsection{The exact remainder in the submersion inequality}\label{remainder}

We can recover the two squares omitted in \eqref{cost} directly
from O'Neill's formula. This identifies the geometric source of
the remainder in the computational check below.
On the four unit quaternion factors of \(\mathcal F\), with metric
weights \(1/2,1/5,2,1\), consider the isometric action
\[
 (a,c)\cdot(p,b,g,h)=(a p c^{-1},b a^{-1},c g a^{-1},h c^{-1}).
\]
It preserves \(\mathcal F\), and each orbit meets \(g=h=1\)
exactly once, by taking \(c=h\) and \(a=hg\). Since \(\mathcal F\)
on this section is the identity, the orbits are the fibers.
For imaginary quaternions \(A,C\) the vertical Killing field is
\[
 Z_{A,C}=(A p-p C,-bA,Cg-gA,-h C).
\]
At the central point \((i,1,1,1)\), the squared norm for
\((A,C)=(t i,u i)\) is
\(\frac52(t-u)^2+\frac15 t^2+u^2\).
These two vertical directions are orthogonal to those with
\(A,C\perp i\). Their Gram matrix and inverse are
\[
 \mathcal H=\begin{pmatrix}27/10&-5/2\\-5/2&7/2\end{pmatrix},
 \qquad
 \mathcal H^{-1}=\frac1{32}\begin{pmatrix}35&25\\25&27\end{pmatrix}.
\]

Let \(Y_1,Y_2\) denote the horizontal lifts in \eqref{lift} along
the displacement of Section~\ref{four-squares}. O'Neill's tensor
\(\mathcal A\) satisfies
\(\langle\mathcal A_{Y_1}Y_2,Z_{A,C}\rangle
=-\langle\nabla_{Y_1}Z_{A,C},Y_2\rangle\), by differentiating
orthogonality using a horizontal extension of \(Y_2\).
In the next formula all cross products are in
\(\operatorname{Im}\mathbb H\). Differentiating the four components
of \(Z_{A,C}\) in the ambient Euclidean spaces and pairing with
the tangent vectors in \eqref{lift} yields
\begin{align*}
 \langle\nabla_{Y_1}Z_{A,C},Y_2\rangle
 &=2\langle A+C,X_1\times X_2\rangle
   +5\langle A,\beta_1\times\beta_2\rangle\\
 &\quad+\tfrac12\langle A+C,D_1\times D_2\rangle
   +\langle C,E_1\times E_2\rangle .
\end{align*}
For example the first term is
\(2\langle A X_1-X_1 C,X_2\rangle\), since \(X_1,X_2\) are
imaginary along this curve. The four cross products vanish at
\(\delta=0\) and have derivatives \(\zeta i,\eta_1 i,a_0 i,b_0 i\),
respectively. Put
\[
 R_1=2\zeta+5\eta_1+a_0/2,\qquad R_2=2\zeta+a_0/2+b_0 .
\]
The derivative of the pairing with \(\nabla_{Y_1}Z_{A,C}\) is
\(R_1\langle A,i\rangle+R_2\langle C,i\rangle\).
Since the pairing itself vanishes at zero, only the central inverse
Gram matrix enters the coefficient of \(\delta^2\) in
\(3|\mathcal A_{Y_1}Y_2|^2\). That coefficient is
\begin{equation}\label{extra}
 \begin{aligned}
 Q_{\rm rem}
 &=3(R_1,R_2)\mathcal H^{-1}(R_1,R_2)^t\\
 &=\tfrac3{56}(7r-20m+51\eta_1+61\zeta)^2
   +\tfrac{15}{14}(m+2\eta_1-2\zeta)^2 .
 \end{aligned}
\end{equation}
The product curvature gives exactly the four terms in \eqref{cost}
at this order. Consequently \(Q_4+Q_{\rm rem}\) is the full
coefficient in the raised frame along \(\delta=s\). Its quadratic
part is positive definite by \eqref{four-square-polynomial}.
Substitution shows that all four partial derivatives vanish at
\[
 (r,m,\eta_1,\zeta)=\frac1{1262000}
 (811958,834742,-17091,207675).
\]
Evaluating there gives the exact minimum
\begin{equation}\label{exact}
 36^2 M_\epsilon(h)=\min (Q_4+Q_{\rm rem})
 =\frac{4234537}{2524000}.
\end{equation}

\section{Completion of the proof}
\begin{proof}[Proof of Theorem~\ref{thm}]
Choose \(0<\lambda\le1\) small enough that the absolute uniform error in
\eqref{uniform} is less than half the lower bound in \eqref{positive}.
The vertical contribution in \eqref{uniform} is nonnegative on II
by \eqref{det}, so \(M_\epsilon(h+\lambda k)\) is uniformly
positive there. On I the same equations and boundedness of
\(M_\epsilon(h)\) give
\[
 M_\epsilon(h+\lambda k)\ \ge\ \frac{\lambda^2}{4\epsilon^2}-C
\]
for a constant \(C\) independent of \(\epsilon\).
Fix \(0<\epsilon\le1\) sufficiently small that the right side is positive.
For these fixed choices compactness gives \(s_1>0\) such that
\(g_\epsilon+s(h+\lambda k)\) is positive definite for \(|s|\le s_1\).

For these fixed parameters the quadratic form in \eqref{tay} in
\((v,s)\) is positive definite on every normal disk by \eqref{min}.
Compactness gives a uniform positive lower bound times
\(|v|^2+s^2\) for this form, say with factor \(\mu>0\).
Decrease the tubular radii and the upper bound on \(|s|\) until
the absolute cubic remainder in \eqref{tay} is at most
\(\mu(|v|^2+s^2)/2\). This step requires no uniformity as
\(\epsilon\) tends to zero. Away from these neighborhoods the
background sectional curvature has a positive minimum. Continuity
on the compact plane bundle gives positivity there as well for small
\(|s|\). The metric is real analytic by
\eqref{co} and \eqref{tensors}. In each of the finitely many local
frames the squared area in the denominator stays bounded above
for small \(s\). Dividing the numerator bound by this upper bound,
and decreasing the constant on the compact complement if necessary,
gives \(\min\sec\ge c s^2\).
\end{proof}

\paragraph{Symmetry.}
The construction retains the diagonal \(G_2\) action. It has
cohomogeneity two. Indeed, \((p_e,q_e)\) ranges over the closed
unit disk. Over its interior the imaginary parts of \(p,q\) are
independent, with Gram matrix determined by these two numbers.
Transitivity of \(G_2\) on imaginary orthonormal pairs shows that
each such fiber is one orbit.

\paragraph{Independent computational check.}
The last two lines of output from \texttt{check\_matrix.py} give the
minimized coefficient of \(s^2\) in the curvature numerator for
\(g_\epsilon+s h\) on family~II in two different frames. The change
of frame in Section~\ref{angular-frame} multiplies the area bivector
by \(\det S=36\) and hence the curvature numerator by \(36^2\).
Each line gives the value of the left side of the indicated
inequality and provides a check on \eqref{exact}.
\begin{alignat*}{2}
 &\text{Angular frame, \eqref{positive}}\qquad
 & M_\epsilon(h)&=\frac{4234537}{3271104000}
    >\frac{15607}{16000\cdot36^2},\\[3pt]
 &\text{Raised frame, \eqref{raised-bound}}
 & 36^2 M_\epsilon(h)&=\frac{4234537}{2524000}
    >\frac{15607}{16000}.
\end{alignat*}

To obtain the first value, the program expands the induced metric on
\(\mathcal N\) through degree four in round graph coordinates and \(s\).
It then computes the quadratic term of the curvature numerator directly
from the metric and its first two derivatives, using rational arithmetic.
Write \(v=(r,a,b,d)^t\) for the four variables in the program. The
base velocity is \((re,0)\). With \(W_1=(u,0)\) and \(W_2=(0,w)\),
the ordinary derivatives of \(U,V\) in the graph chart are
\(aW_1+bW_2\) and \(dW_1\), respectively,
after removing the redundant tilt. Along \(\delta=s\) the coefficient
of \(s^2\) in the angular frame is
\[
 P(v)=\frac{v^t Dv+2c^t v+180}{93312},\qquad
 \begin{pmatrix}D&c\\c^t&180\end{pmatrix}=
 \begin{pmatrix}
  104&-548&-1324&-676&-13\\
  -548&4257&9882&6480&-97\\
  -1324&9882&23652&14328&-65\\
  -676&6480&14328&16848&-65\\
  -13&-97&-65&-65&180
 \end{pmatrix}.
\]
The leading block \(D\) is positive definite, so the minimum occurs at
\(v=-D^{-1}c\). Thus \eqref{min} gives
\[
 M_\epsilon(h)=\min_v P(v)
 =\frac{180-c^tD^{-1}c}{93312}=\frac{4234537}{3271104000}.
\]

To compare the two calculations before minimization, raise the
covectors of Section~\ref{four-squares} using \eqref{quat}.
In the basis \(W_1,W_2\), the first-order tilt matrix of the resulting
vectors is
\[
 \frac12\begin{pmatrix}13&-5\\-5&13\end{pmatrix}
 \begin{pmatrix}\xi&\zeta\\\eta_1&\omega\end{pmatrix}
 +\frac r2\begin{pmatrix}0&1\\1&0\end{pmatrix}.
\]
The last term comes from differentiating the cometric as the base
point moves. Multiplying this matrix on the right by \(G=S^{-1}\)
returns the central frame to \(U,V\). Call the resulting tilt matrix
\(K\). The redundant tilt adds a multiple of
\(\operatorname{diag}(1,-1)\) to \(K\), so we take
\((a,b,d)=(\operatorname{tr}K,K_{21},K_{12})\). Substituting
\(m=\xi+\omega\) gives
\[
 144\begin{pmatrix}a\\b\\d\end{pmatrix}=
 \begin{pmatrix}
 -10&194&-130&-130\\
 13&-65&169&25\\
 13&-65&25&169
 \end{pmatrix}
 \begin{pmatrix}r\\m\\\eta_1\\\zeta\end{pmatrix}.
\]
With this substitution the program verifies the identity
\[
 36^2 P(v)=Q_4(r,m,\eta_1,\zeta)+Q_{\rm rem}(r,m,\eta_1,\zeta).
\]
Thus the constant \(5/2\) from \eqref{fixed} and the linear term
\(-r/2-2m\) from \eqref{mixedformula} agree exactly with those in
\eqref{four-square-polynomial}. The two squares obtained by direct
curvature calculation agree with O'Neill's term \eqref{extra}.
The proof of Theorem~\ref{thm} uses only the lower bound
\eqref{raised-bound} and is independent of the program.

\end{document}